\documentclass[12pt,reqno]{amsart}
\usepackage{geometry}
\usepackage{amsmath,amssymb,amsthm}
\usepackage{xcolor}
\usepackage{tikz}
\usetikzlibrary{arrows.meta}
\usepackage{caption}
\usepackage[colorlinks=true,linkcolor=blue,citecolor=blue,urlcolor=blue]{hyperref}
\hypersetup{pdftitle={Nonnegativity of the Complete cd-index of Bruhat Intervals},pdfsubject={Section structure revised; theorem and equation numbering updated}}
\newtheorem{theorem}{Theorem}[section]
\newtheorem{lemma}[theorem]{Lemma}
\newtheorem{proposition}[theorem]{Proposition}
\newtheorem{corollary}[theorem]{Corollary}

\newtheorem{remark}[theorem]{Remark}

\numberwithin{equation}{section}
\newcommand{\Z}{\mathbb Z}
\newcommand{\R}{\mathbb R}
\newcommand{\PP}{\mathcal P}
\newcommand{\OO}{\mathcal O}
\newcommand{\BG}{\mathcal B}
\newcommand{\wt}{\operatorname{wt}}
\newcommand{\first}{\operatorname{first}}
\newcommand{\rev}{\mathrm{rev}}
\newcommand{\Span}{\operatorname{span}}

\newcommand{\cdalg}{\Z\langle c,d\rangle}
\newcommand{\cdpos}{\Z_{\geq0}\langle c,d\rangle}
\newcommand{\abalg}{\Z\langle a,b\rangle}
\newcommand{\ind}{\mathbf 1}
\newcommand{\edge}[1]{\xrightarrow{#1}}

\title[The complete $cd$-index of Bruhat intervals]{The complete $cd$-index of Bruhat intervals}
\date{}

\author{Feng Gu}
\address[Feng Gu]{Center for Combinatorics, LPMC, 
Nankai University, Tianjin 300071, P.R. China}
\email{fgu@mail.nankai.edu.cn}

\author{Peter L. Guo}
\address[Peter L. Guo]{Center for Combinatorics, LPMC, 
Nankai University, Tianjin 300071, P.R. China}
\email{lguo@nankai.edu.cn}

\author{Zhuowei Lin}
\address[Zhuowei Lin]{Center for Combinatorics, LPMC, 
Nankai University, Tianjin 300071, P.R. China}
\email{zwlin0825@163.com}

\author{Jiaji Liu}
\address[Jiaji Liu]{Center for Combinatorics, LPMC, 
Nankai University, Tianjin 300071, P.R. China}
\email{1120240006@mail.nankai.edu.cn}

\begin{document}
\begin{abstract}
In this paper, we prove that the complete $cd$-index of every Bruhat interval in a Coxeter group has nonnegative integer coefficients, as conjectured by Billera and Brenti. The proof is based on Karu's decomposition of 
the complete $cd$-index. As an application, we confirm a  conjecture of Ferroni,
Matherne and Vecchi asserting that  the $\gamma$-coefficients in the  Coxeter
Chow polynomial of every Bruhat interval are nonnegative integers.
\end{abstract}

\maketitle

\newtheorem{conjecture}[theorem]{Conjecture}

\section{Introduction}

The $cd$-index was introduced by Bayer and Klapper \cite{BayerKlapper} in order to  study the  flag $f$-vectors of convex polytopes.  
Let $P$ be a finite graded poset of rank $n+1$ with a minimum
element $\hat{0}$ and a maximum element $\hat{1}$.
For each $A\subseteq[n]:=\{1,\ldots,n\}$, let $f_A(P)$ denote
the number of chains from $\hat{0}$ to $\hat{1}$ whose intermediate
elements have ranks precisely those in $A$. 
The flag $f$-vector is the sequence $(f_A(P))_{A\subseteq[n]}$, and  the flag $h$-vector $(h_A(P))_{A\subseteq[n]}$ of $P$ is given by
\[
 h_A(P)=\sum_{B\subseteq A}(-1)^{|A|-|B|}f_B(P).
\]
Suppose that  $a$ and $b$ are two noncommuting variables. For $A\subseteq [n]$, let  $w_A$
be the word of length $n$ whose $i$th letter is $b$ if $i\in A$
and $a$ otherwise. The $ab$-index of $P$ is defined as
\[
 \Psi_P(a,b)=\sum_{A\subseteq[n]}h_A(P)w_A.
\]
Bayer and Klapper~\cite{BayerKlapper} showed that the generalized
Dehn--Sommerville relations of Bayer and Billera \cite{BayerBillera}
are equivalent to the existence of a unique polynomial
$\Phi_P(c,d)$ in the noncommuting variables
$c=a+b$ and $d=ab+ba$ such that
\[
 \Phi_P(a+b,ab+ba)=\Psi_P(a,b).
\]
This polynomial is called the  {$cd$-index} of $P$.
In particular, every Eulerian poset satisfies the generalized
Dehn--Sommerville relations, and thus it admits a $cd$-index.

Determining when the $cd$-index has nonnegative coefficients has long been a major problem in the study of the $cd$-index.  
In 1994, Stanley \cite{Stanley} proved the nonnegativity of the $cd$-index
for the augmented face posets of $S$-shellable regular CW-spheres.
Stanley  further conjectured that the same holds for all Gorenstein$^*$ posets.
This conjecture was settled by  Karu \cite{KaruFans}  
  using the theory of sheaves on posets.

Among the important examples of Gorenstein$^*$ posets are
Bruhat intervals of Coxeter groups, see  \cite{BjornerWachs,Humphreys} for a  thorough treatment on the Bruhat order of Coxeter groups. For $u\leq v\in W$ in the Bruhat order of a Coxeter group $W$, let  $[u,v]=\{x\in W\colon u\leq x\leq v\}$ be the Bruhat interval.  Based on  Dyer's reflection
labeling \cite{DyerShellings},  Billera and Brenti \cite{BilleraBrenti} showed that  the $ab$-index of $[u,v]$ can be 
expressed as the sum of the ascent--descent words of all
maximal chains from $u$ to $v$.
By extending this  to all
directed paths from $u$ to $v$ in the Bruhat graph,
Billera and Brenti \cite{BilleraBrenti} defined  the
 {complete $cd$-index} of $[u,v]$, whose
highest degree  component is the ordinary
$cd$-index of $[u,v]$. It was shown in \cite[Theorem 4.1]{BilleraBrenti} that  the Kazhdan--Lusztig polynomial  $P_{u,v}(q)$ 
can be explicitly expressed in terms of the coefficients in the  complete  $cd$-index of $[u,v]$.

Let us give a quick overview of the {complete $cd$-index} of a Bruhat interval. See Section \ref{sec:preliminaries} for undefined notation and terminology. 
Let $(W,S)$ be a Coxeter system with $S$ a finite set of simple reflections. Fix a reflection order, denoted $\OO$, on the set $T=\{wsw^{-1}\colon w\in W,\ s\in S\}$ of its reflections. 
  For $u<v$ in the Bruhat order and $h\geq 1$, let $\PP_h(u,v)$
denote the set of directed Bruhat paths from $u$ to $v$
with exactly $h$ edges. To each path
\[
 p=(u=x_0\edge{r_1}x_1\edge{r_2}\cdots\edge{r_h}x_h=v)\in \PP_h(u,v),
\]
where $r_i=x_{i-1}^{-1}x_i$ is a reflection in $T$, associate
the ascent--descent word
$\wt_{\OO}(p)=\epsilon_1\cdots\epsilon_{h-1}$, where
$\epsilon_i=a$ if $r_i<_{\OO}r_{i+1}$ and $\epsilon_i=b$
otherwise. Billera and Brenti \cite{BilleraBrenti} proved
that there exists a unique  polynomial $\widetilde\Phi_{u,v}^{(h)}(c,d)$ in noncommuting variables $c$ and $d$ independent of the choice of  $\OO$, with $c=a+b$ and $d=ab+ba$, 
such that 
\[
\widetilde\Phi_{u,v}^{(h)}(c,d)=\sum_{p\in\PP_h(u,v)}\wt_{\OO}(p). 
\]
Moreover,   setting  $\deg c=1$ and $\deg d=2$, $\widetilde\Phi_{u,v}^{(h)}(c,d)$ is a homogeneous $cd$-polynomial
of degree $h-1$. 
The complete $cd$-index of $[u,v]$ is defined as
\[
 \widetilde\Phi_{u,v}(c,d)
 =\sum_{h=1}^{\ell(v)-\ell(u)}\widetilde\Phi_{u,v}^{(h)}(c,d).
\]

Billera and Brenti
{\cite[Conjecture~6.1]{BilleraBrenti}} conjectured that $\widetilde\Phi_{u,v}(c,d)$ has nonnegative coefficients. This conjecture was also included in  Billera's 
2010 ICM lecture \cite[Conjecture 2]{BilleraICM} and   Brenti's 2024 survey  \cite[Conjecture 1.8]{BrentiOpen}.

\begin{conjecture}[{\cite[Conjecture 6.1]{BilleraBrenti}}]
\label{conj:BB}
For every Coxeter system $(W,S)$ and all $u<v$ in $W$,
we have $\widetilde\Phi_{u,v}(c,d)\in\cdpos$.
\end{conjecture}

We mention some partial progress. 
Blanco \cite{BlancoDihedral,BlancoShortest} established the
conjecture for dihedral intervals and proved the nonnegativity
of the lowest degree component whenever there is a unique
increasing shortest Bruhat path.
Karu \cite{KaruComplete} introduced a  {flip condition}
under which the coefficient of a $cd$-word admits a
combinatorial interpretation in terms of Bruhat paths.
Using Dyer's proof of Cellini's conjecture \cite{DyerCellini},
Karu \cite{KaruComplete}  established nonnegativity for all $cd$-words containing
at most one $d$. Fan and He proved the  nonnegativity for the coefficients of  $dc^idc^j$ 
 \cite{FanHeNonnegative} and verified Karu's  flip 
condition for Boolean Bruhat intervals~\cite{FanHeBoolean}.
Blanco~\cite{BlancoFlip} gave a
combinatorial interpretation of the degree-two component in terms of flip posets.

In this paper, we
  prove Conjecture \ref{conj:BB} in full generality.   

\begin{theorem}\label{thm:main}
For every Coxeter system $(W,S)$ and all $u<v$ in $W$, the homogeneous component   $\widetilde\Phi_{u,v}^{(h)}(c,d)$ has  nonnegative integer coefficients. 
\end{theorem}

We shall  prove a stronger nonnegativity  for
$\widetilde\Phi_{u,v}^{(h)}(c,d)$.
Following Karu \cite{KaruComplete},  for an initial segment  $J\subseteq T$ of  $\OO$,   let $Q_{u,v}^{J,h}(a,b)$ be the sum
defining $\widetilde\Phi_{u,v}^{(h)}(c,d)$ restricted to paths whose first
reflection lies in  $J$, see Section \ref{sec:restricted} for the precise definition.
Karu \cite[Theorem 5.1]{KaruComplete} showed  that there exists a 
unique decomposition
\begin{equation}\label{KD-09}
 Q_{u,v}^{J,h}(a,b; \OO)=F_{u,v}^{J,h}(c,d; \OO)+aG_{u,v}^{J,h}(c,d; \OO),\qquad F_{u,v}^{J,h}(c,d; \OO), G_{u,v}^{J,h}(c,d; \OO)\in\cdalg.
\end{equation}
Note that the polynomials in \eqref{KD-09} depend on the reflection $\OO$. 

The following result can be viewed as a refinement of Theorem \ref{thm:main}. 

\begin{theorem}\label{thm:restricted}
Under the  reflection order  $\OO$ defined by a linear functional  in  \eqref{eq:order}, 
both  $F_{u,v}^{J,h}(c,d; \OO)$ and $G_{u,v}^{J,h}(c,d; \OO)$ in Karu's decomposition belong to $\cdpos$.  
\end{theorem}

Taking $J=T$, we  have $ Q_{u,v}^{T,h}(a,b;\OO)=\widetilde\Phi_{u,v}^{(h)}(c,d)$, and so  
$\widetilde\Phi_{u,v}^{(h)}(c,d)=F_{u,v}^{T,h}(c,d; \OO)$ since the decomposition in \eqref{KD-09} is unique. 
Thus   Theorem \ref{thm:restricted} leads to a proof of 
Theorem \ref{thm:main}.

\begin{remark}
Karu \cite[Definition 4.7]{KaruComplete} introduced the
 {strong flip condition} on monomials in the complete $cd$-index of $[u,v]$, and  observed
 that   the strong flip condition is equivalent to the
  nonnegativity of $G_{u,v}^{J,h}(c,d; \OO)$  \cite[p. 539]{KaruComplete} for some reflection order $\OO$.   
Therefore Theorem \ref{thm:restricted} establishes
Karu's strong flip condition.
\end{remark}

A consequence of Theorem \ref{thm:main} concerns the Coxeter Chow polynomial $H_{u,v}(q)$
introduced by Ferroni, Matherne  and Vecchi \cite{FMV}.
By \cite[Theorem~6.10]{FMV}, each $\gamma$-coefficient
of $H_{u,v}(q)$ is a nonnegative linear combination of
the coefficients of $\widetilde\Phi_{u,v}(c,d)$.
Therefore, Theorem \ref{thm:main} proves  the 
$\gamma$-positivity conjecture \cite[Conjecture 6.13]{FMV}.

\begin{corollary}\label{cor:chow}
The Coxeter Chow polynomial $H_{u,v}(q)$ of every Bruhat
interval $[u,v]$ with $u<v$ is $\gamma$-positive.
That is, for $n=\ell(v)-\ell(u)-1$, we have
\[
 H_{u,v}(q)=
 \sum_{i=0}^{\lfloor n/2\rfloor}
 \gamma_i\, q^i(1+q)^{n-2i},
 \qquad \gamma_i\in\Z_{\geq0}.
\]
\end{corollary}

We remark that  Gao, Gui, Zeng  and Zhang~\cite{GGZZ} recently constructed a Chow
ring for each Bruhat interval $[u,v]$ whose Hilbert series is the
Coxeter Chow polynomial $H_{u,v}(q)$. Corollary \ref{cor:chow}
  implies that this Hilbert series is  $\gamma$-positive.

This paper is organized as follows.
In Section \ref{sec:preliminaries}, we lay out basic knowledge used in this paper. In Section~\ref{sec:restricted},
we review Karu's decomposition in \eqref{KD-09}, and provide a recurrence satisfied by  $F_{u,v}^{J,h}(c,d; \OO)$.
In Section \ref{sec:dihedral}, we construct bijections
between Bruhat paths with respect to different reflection
orders. In Section \ref{sec:initial}, we use these bijections
to derive a recurrence relation  for $G_{u,v}^{J,h}(c,d; \OO)$. Based on the recurrence relations for $F_{u,v}^{J,h}(c,d; \OO)$ and  $G_{u,v}^{J,h}(c,d; \OO)$,  we   finish the proof  of  Theorem \ref{thm:restricted} in   Section \ref{sec:nonnegativity}.

\subsection*{Acknowledgements}
This work was supported by the National Natural Science Foun
dation of China (No. 12371329) and the Fundamental Research Funds for the Central
Universities (No. 63263094).

\subsection*{AI disclosure}
These results emerged from a collaboration between the authors and various versions of ChatGPT, with both the authors
and the AI contributing key ideas. The authors have read, understood, and rewritten all the arguments and
take full responsibility for this work. We plan to further improve the exposition, especially in
Sections \ref{sec:dihedral} and \ref{sec:initial}, and to post an updated version in the near future.

\section{Preliminaries}\label{sec:preliminaries}

Let $(W,S)$ be a Coxeter system, where  $S$ is a finite set of simple reflections. The rank of $W$ is $|S|$.  For $w\in W$,  the length $\ell(w)$ of $w$ is the least
number of simple reflections appearing  in an expression for $w$; an expression of this
length is  a reduced expression. Let
$T=\{wsw^{-1}:w\in W,\ s\in S\}$ denote the set of reflections.

Following Dyer~\cite{DyerBruhatGraph}, the {Bruhat graph}
$\BG(W)$ of $W$ has vertex set $W$ and directed edges
\[
 x\edge r xr\quad\Longleftrightarrow\quad r\in T,\qquad\ell(xr)>\ell(x).
\]
The  {Bruhat order} $\leq$ on $W$ is the reflexive transitive closure of these edge. For $u\leq v$ in $W$, let $[u,v]=\{x\in W:u\leq x\leq v\}$ be the associated Bruhat interval. For a subset
$X\subseteq W$, write
$\BG(W)|_X$ for the induced directed graph, keeping every edge whose endpoints
are both in $X$. A  {Bruhat path} is a directed path in $\BG(W)$.
For $u<v$, let $\PP_h(u,v)$ be the set of paths from $u$ to $v$ with exactly
$h\geq1$ edges. Thus a path in $\PP_h(u,v)$ has the form
$$p=(u=x_0\edge{r_1}x_1\edge{r_2}\cdots\edge{r_h}x_h=v),$$with
$r_i=x_{i-1}^{-1}x_i$. Its initial subpath consists of its first several edges;
the remaining subpath is its  {tail}. Concatenation of paths with matching
endpoints will be denoted by a dot.

A  {reflection subgroup} is a subgroup $D\subseteq W$ generated by reflections in a subset 
of $T$. Its canonical Coxeter generators are
\[
 S_D=\{t\in D\cap T:N_W(t)\cap D=\{t\}\},
\]
where 
\[
 N_W(w)=\{r\in T:\ell(wr)<\ell(w)\}.
\]
By Dyer's result  \cite[Theorem 1.8]{DyerThesis}, $(D,S_D)$ is a Coxeter system with reflection set $D\cap T$,  see also \cite{DyerSubgroups}. The length  $\ell_D$ of an element $x\in D$ is computed using elements of 
$S_D$, and possibly  differs from  its length  $\ell(x)$ in $W$. A reflection subgroup $D$ is  {dihedral}
when $S_D$ has exactly two elements. A  {reflection order} $\OO$ \cite[Definition 2.1]{DyerShellings} is a total order
on $T$ whose restriction to every dihedral reflection subgroup with canonical
generators $s,t$ is one of the following two orders:
\[
\begin{aligned}
s&\prec sts\prec ststs\prec\cdots\prec tstst\prec tst\prec t,\\
t&\prec tst\prec tstst\prec\cdots\prec ststs\prec sts\prec s,
\end{aligned}
\]
where $\prec$ denotes $\OO$.  Notice that the reverse order $\OO^{\rev}$ of $\OO$ is also an reflection order.

For a reflection  order and a Bruhat path 
$$p=(u=x_0\edge{r_1}x_1\edge{r_2}\cdots\edge{r_h}x_h=v),$$
 define its
 {ascent--descent word} by
\[
 \wt_{\OO}(p)=\epsilon_1\cdots\epsilon_{h-1},
 \qquad \epsilon_i=\begin{cases}a,&r_i<_{\OO}r_{i+1},\\
 b,&r_i>_{\OO}r_{i+1}.\end{cases}
\]
 Note that  a word of a one-edge path
is the empty word, interpreted as $1$.  

Let $\abalg$ be the free associative algebra over $\Z$ on noncommuting variables $a,b$. Specifically, the elements
are finite integer linear combinations of words on $a$ and $b$, and multiplication concatenates
words. In this algebra, we set 
\[
 c=a+b,\qquad d=ab+ba,
\]
with $\deg c=1$ and $\deg d=2.$
A $cd$-word is a product of copies of $c,d$, including the empty product $1$. Clearly, the   degree  of a $cd$-word is the number of copies of $c$ plus twice the number of
copies of $d$. A polynomial is homogeneous of degree $n$ if all its nonzero
monomials have degree $n$; the zero polynomial is admitted in every homogeneous
component. Identify the algebra of $cd$-polynomials with the subalgebra
$\cdalg$, and write $\cdpos$ for its polynomials with nonnegative integer
coefficients in the $cd$-word basis. Note that there is no nonzero polynomial relation between $c=a+b$ and $d=ab+ba$ in
$\mathbb Q\langle a,b\rangle$, and  hence the $cd$-words are linearly independent
~\cite[p.~39]{BayerKlapper},  see also \cite{DicksFormanek}.

Define an algebra involution $P\mapsto\overline P$ on $\abalg$ by letting $\overline a=b$ and $\overline b=a$. For example,  we have $\overline{aabab} =bbaba$. 
By definition, it follows that this involution  fixes every $cd$-polynomial. For an $ab$-word $w$, we use $[w]P$ to denote  its
coefficient in $P$. According to Billera and Brenti
 \cite[Theorem 2.2, Corollary 2.3, and
Proposition 2.9]{BilleraBrenti}, there exists a unique  $\widetilde\Phi_{u,v}^{(h)}(c,d)\in \cdalg$ such that 
\begin{equation}\label{eq:Psi}
 \widetilde\Phi_{u,v}^{(h)}(a+b,ab+ba)=\sum_{p\in\PP_h(u,v)}\wt_{\OO}(p),
\end{equation}
which is independent of the choice of the reflection order $\OO$. As mentioned in the introduction, the complete $cd$-index of a Bruhat interval $[u,v]$ is defined  as
\[
 \widetilde\Phi_{u,v}(c,d)
 =\sum_{h=1}^{\ell(v)-\ell(u)}\widetilde\Phi_{u,v}^{(h)}(c,d).
\]

Let $V=\bigoplus_{s\in S}\R\alpha_s$ be the standard geometric realization of $(W, S)$,
with bilinear form
\[
 B(\alpha_s,\alpha_t)=\begin{cases}
 1,&s=t,\\
 -\cos(\pi/m_{st}),&s\ne t,\ m_{st}<\infty,\\
 -1,&m_{st}=\infty,
 \end{cases}
 \qquad s(v)=v-2B(v,\alpha_s)\alpha_s.
\]
The simple roots are   $\{\alpha_s\colon s\in S\}$, and the root system is
$\Phi=\{w\alpha_s:w\in W,s\in S\}$. Let $\Phi^+$ be the set of   positive roots, namely, the roots  
 with nonnegative coordinates in this basis. Denote by  $\Phi^-=-\Phi^+$ the set of negative roots.
For $\alpha\in\Phi$, the reflection $t_\alpha$ acts by
$t_\alpha(v)=v-2B(v,\alpha)\alpha$. It is clear that  $t_\alpha=t_{-\alpha}$.
The following is a standard characterization: 
\[
 \ell(wt_\alpha)>\ell(w)\quad\Longleftrightarrow\quad w\alpha\in\Phi^+
 \qquad(\alpha\in\Phi^+),
\]
see for example 
 \cite[Sections 5.3--5.7]{Humphreys}.

 For a reflection subgroup $D$ of $W$, its root
system and positive roots are $\Phi(D)=\{\alpha\in\Phi:t_\alpha\in D\}$ and
$\Phi^+(D)=\Phi(D)\cap\Phi^+$.  The same length criterion holds with
$\ell_D$ and $\Phi^+(D)$ \cite[Theorem 1.8(iii) and Equation (3.1.8)]{DyerThesis}.

Choose a linear functional $H:V\to\R$, which is  positive on   simple roots.
It is then positive on every positive root. The  {normalized root}
$\widehat{\alpha}=\alpha/H(\alpha)$ is the intersection of the positive ray of $\alpha$
with the affine hyperplane $\{v:H(v)=1\}$. A linear functional $f:V\to\R$
is called  {generic for these normalized roots} if
$f(\widehat{\alpha})\ne f(\widehat{\beta})$ whenever $\alpha,\beta\in\Phi^+$ are distinct.
For finite $S$, such functionals exist, and the order defined by
\begin{equation}\label{eq:order}
 t_\alpha<_{\OO}t_\beta\quad\Longleftrightarrow\quad
 f(\widehat{\alpha})<f(\widehat{\beta})
\end{equation}
is a reflection order 
 \cite{DyerThesis}. It   should be pointed out  that not every reflection order on $T$ can be generated in the way as given  in \eqref{eq:order}. 

In the following of this paper, we shall always assume that $\OO$ is a reflection order defined by some linear functional $f$ as  in \eqref{eq:order}. Notice that the reverse reflection order  $\OO^{\rev}$ of $\OO$ corresponds to  the functional $-f$.

\section{Karu's decomposition}\label{sec:restricted}

Fix a Coxeter system $(W, S)$ and a reflection order $\OO$ on $T$. 
 An  {initial segment} (or initial section)   with respect to  $\OO$ is a subset $J$ of $T$
such that $r\in J$ and $s<_{\OO}r$ imply $s\in J$~\cite[Section 2]{DyerShellings}. 
For $u<v\in W$ and  an initial segment $J$ of  $\OO$, write  
\begin{equation*}
 Q^{J,h}_{u,v}(a,b;\OO)=\sum_{\substack{p\in\PP_h(u,v)\\r_1\in J}}\wt_{\OO}(p).
\end{equation*}
Karu \cite[Section 2 and Theorem 5.1]{KaruComplete} established the  existence and uniqueness of the following decomposition:
\begin{equation}\label{eq:Karu}
 Q_{u,v}^{J,h}(a,b;\OO)=F_{u,v}^{J,h}(c,d; \OO)+aG_{u,v}^{J,h}(c,d; \OO),
\qquad F_{u,v}^{J,h}(c,d; \OO),G_{u,v}^{J,h}(c,d; \OO)\in\mathbb Z\langle c,d\rangle,
\end{equation}
with the setting $c=a+b$ and $d=ab+ba$.

We   give  a recurrence for $F_{u,v}^{J,h}(c,d; \OO)$ by grouping Bruhat
paths according to their first edge. 

\begin{proposition}
For   every initial segment $J$  and 
$h\geq2$, we have
\begin{equation}\label{eq:F-recurrence}
 F_{u,v}^{J,h}(c,d; \OO)=
 \sum_{\substack{u\edge r x\leq v\\r\in J}}
 \bigl(cF_{x,v}^{<r,h-1}(c,d; \OO)+dG_{x,v}^{<r,h-1}(c,d; \OO)\bigr),
\end{equation}
where $<r$ denotes  the initial segment $\{t\in T\colon t<_\OO r\}$. 
\end{proposition}

\begin{proof}
Fix $h\geq2$ and a first edge $u\edge r x$. For simplicity, denote 
$\Phi=\widetilde\Phi_{x,v}^{(h-1)}(c,d)$ and
$Q=Q_{x,v}^{<r,h-1}(a,b; \OO)=F+aG$, where
$F=F_{x,v}^{<r,h-1}(c,d; \OO)$ and
$G=G_{x,v}^{<r,h-1}(c,d; \OO)$.
Denote 
\begin{equation*}
N_r:=N_r(u,v;h,\OO)
=
\sum_{p\in\PP_{h-1}(x,v)}
\wt_{\OO}\bigl((u\edge{r}x)\cdot p\bigr).
\end{equation*}
By the definition of \(N_r\), tails whose first reflection is below
\(r\) contribute \(bQ\) after prepending the first edge, while those
whose first reflection is above \(r\) contribute \(a(\Phi-Q)\). Thus
\begin{equation}\label{eq:N}
 \begin{aligned}
 N_r&=bQ+a(\Phi-Q)\\
    &=a\Phi+(b-a)(F+aG)\\
    &=cF+dG+a(\Phi-2F-cG).
 \end{aligned}
\end{equation}
The $cd$-part of this expression is $cF+dG$. Summing over first
edges with $r\in J$ and using the uniqueness of the decomposition in \eqref{eq:Karu}, we obtain
\eqref{eq:F-recurrence}.
\end{proof}

We will further  establish a recurrence relation for $G_{u,v}^{J,h}(c,d; \OO)$, as given in \eqref{eq:G-recurrence}  in  Section \ref{sec:initial}. The proof   requires  bijections between the Bruhat paths developed in Section \ref{sec:dihedral}.

\section{Bijections between Bruhat paths for different reflection orders}\label{sec:dihedral}

In this section, we construct bijections between directed Bruhat paths as the
reflection order changes from \(\OO\) to \(\OO^{\rev}\). The construction relies on properties of dihedral reflection subgroups.

We write \(I_2(m)\) for the dihedral Coxeter group on $s,t$ such that the order of $st$ is $m$, where \(m=\infty\) means that \(st\) has no
defining relation. For a reflection subgroup \(D\), write
\(\BG(D)\) for the Bruhat graph of \((D,S_D)\), whose reflection
set is \(D\cap T\).

\begin{lemma}[\cite{DyerThesis}\label{lem:coset}]
Let $U$ be the plane spanned by two distinct positive roots, and put
\[
 D_U=\langle t_\alpha:\alpha\in\Phi\cap U\rangle.
\]
Then $D_U$ is a finite or infinite dihedral Coxeter group with positive roots
$\Phi^+\cap U$. If $z$ has minimum $\ell_W$-length in a coset $zD_U$, then
\[
 \iota_z:D_U\longrightarrow zD_U,\qquad w\longmapsto zw,
\]
is an isomorphism from $\BG(D_U)$ to $\BG(W)|_{zD_U}$ preserving right
reflection labels: an edge $w\edge r w'$ corresponds to $zw\edge r zw'$.
\end{lemma}

\begin{remark}
 In a finite dihedral group $I_2(m)$, the longest element is the unique element
of maximum Coxeter length, which is $m$. There are two elements of every
length $k$ with $0<k<m$. If $m$ is infinite,  there are two elements
of every positive length. Moreover, a  Bruhat edge joins two elements exactly when
their length difference is  odd.
   
\end{remark}

\begin{lemma}\label{lem:two-edge}
Let $D$ be a finite or infinite dihedral Coxeter group, with Coxeter length
$\ell_D$ and reflection order $\OO$. Consider two directed Bruhat paths
\[
 u\edge{t_1}x\edge{t_2}v,
 \qquad
 u\edge{r_1}y\edge{r_2}v,
 \qquad x\ne y,\quad \ell_D(x)=\ell_D(y).
\]
If $t_1<_{\OO}r_1$, then
\begin{equation*}
 t_1<_{\OO}t_2,\qquad r_1>_{\OO}r_2.
\end{equation*}
\end{lemma}

\begin{proof}
Inverting each vertex converts our right reflection labels into
the left reflection labels used in~\cite{EMS}.
Since $x$ and $y$ have the same length, the two paths are flips
of each other~\cite[Lemma~3.1 and Definition~3.3]{EMS}.
The claim then follows from~\cite[Lemma~3.20]{EMS} and
$t_1<_{\OO}r_1$.
\end{proof}

\begin{proposition}\label{prop:dihedral-bijection}
Let $D$ and $\OO$ be as in Lemma~\ref{lem:two-edge}. Fix $u,v\in D$,
an integer $h\geq1$, and integers
\[
 k_0<k_1<\cdots<k_h,\qquad
 k_0=\ell_D(u),\quad k_h=\ell_D(v),
\]
such that every difference $k_i-k_{i-1}$ is odd.
For each word $w=\epsilon_1\cdots\epsilon_{h-1}\in\{a,b\}^{h-1}$,
there is a unique directed Bruhat path
\[
 p:\quad u=x_0\longrightarrow x_1\longrightarrow\cdots
 \longrightarrow x_h=v
\]
satisfying
\[
 \ell_D(x_i)=k_i\quad(0\leq i\leq h),
 \qquad \wt_{\OO}(p)=w.
\]
\end{proposition}

\begin{proof}
If $h=1$, the length difference is positive and odd, so there is a unique edge
$u\longrightarrow v$, whose ascent--descent word is empty.

Suppose $h\geq2$. Starting with $x_0=u$, choose
$x_1,\ldots,x_{h-1}$ successively. Once $x_{i-1}$ is fixed, there are exactly
two candidates $z$ of length $k_i$. Compare the labels $x_{i-1}^{-1}z$
of the two edges from $x_{i-1}$, and choose as follows:
\begin{itemize}
 \item if $\epsilon_i=a$, choose the vertex with the smaller edge label;
 \item if $\epsilon_i=b$, choose the vertex with the larger edge label.
\end{itemize}
Finally set $x_h=v$. All adjacent length differences are positive and odd,
so the resulting sequence is a directed Bruhat path.

For every $i$, applying Lemma \ref{lem:two-edge} gives 
\[
 \wt_{\OO}(x_{i-1}\longrightarrow x_i\longrightarrow x_{i+1})
 =\epsilon_i,
\]
hence the constructed path has
word $w$. It is obvious this path is uniquely determined.
\end{proof}

Now, we construct
a bijection between directed Bruhat paths for \(\OO\) and
\(\OO^{\rev}\).

Fix a Bruhat interval $[u,v]$, a linear functional $H$, a generic linear functional $f$ and a reflection order $\OO=\OO_f$ in Section~2. We will construct
reflection orders
\[
 \OO=\OO_0,\OO_1,\ldots,\OO_m=\OO^{\rev}
\]
and, for each change $\OO_{j-1}\to\OO_j$, use
Proposition~\ref{prop:dihedral-bijection} to define a path map
\[
 \sigma_j:\PP_h(u,v)\longrightarrow\PP_h(u,v).
\]

For $r\in T$, let $\alpha_r$ be its correspond unique positive root, and put
\[
 \Lambda=\{\alpha_r:x\edge r y\text{ is an edge with }x,y\in[u,v]\}.
\]
This is a finite set. If $|\Lambda|\leq1$, there are no directed paths with
two or more edges, so assume $|\Lambda|\geq2$. Put
\[
 \Delta=\{\widehat{\alpha}-\widehat{\beta}:
 \alpha,\beta\in\Lambda,\ \alpha\ne\beta\}.
\]
Choose $g\in V^*$ such that $g(\delta)\ne0$ for every $\delta\in\Delta$, and
\begin{equation}\label{eq:generic-g}
 f(\delta)g(\eta)-f(\eta)g(\delta)\ne0
\end{equation}
whenever $\delta,\eta\in\Delta$ are not scalar multiples of one another.
Such a choice exists because these conditions exclude only finitely many
proper linear hyperplanes. 

Define
\begin{equation*}
 L_t=\begin{cases}
 (1-t)f+tg,&0\leq t\leq1,\\
 (2-t)g-(t-1)f,&1\leq t\leq2.
 \end{cases}
\end{equation*}
Thus $L_0=f$, $L_1=g$, and $L_2=-f$. For each \(\delta=\widehat{\alpha}-\widehat{\beta}\in\Delta\), we have
\(f(\delta),g(\delta)\ne0\). On \([0,1]\), \(L_t(\delta)\)
joins \(f(\delta)\) to \(g(\delta)\), while on \([1,2]\)
it joins \(g(\delta)\) to \(-f(\delta)\). Exactly one of
these two segments has a zero. Hence, for
each distinct \(\alpha,\beta\in\Lambda\), the equality
\(L_t(\widehat{\alpha})=L_t(\widehat{\beta})\) occurs at exactly one
parameter.

If \(L_t(\delta)=L_t(\eta)=0\) at the same parameter, then
\[
f(\delta)g(\eta)-f(\eta)g(\delta)=0.
\]
By~\eqref{eq:generic-g}, \(\delta\) and \(\eta\) must be
scalar multiples.

List all parameters at which an equality
\[
 L_t(\widehat{\alpha})=L_t(\widehat{\beta}),
 \qquad\alpha,\beta\in\Lambda,\quad\alpha\ne\beta,
\]
occurs as $\theta_1<\cdots<\theta_m$. Set $s_0=0$, $s_m=2$, and choose
$s_j\in(\theta_j,\theta_{j+1})$ for $1\leq j<m$ so that $L_{s_j}$ takes
distinct values on all normalized positive roots. Such choices are possible:
there are countably many pairs of positive roots, and each pair has equal
values at at most one parameter.

As in~\eqref{eq:order}, define the reflection order $\OO_j$ by
\[
 t_\alpha<_{\OO_j}t_\beta
 \quad\Longleftrightarrow\quad
 L_{s_j}(\widehat{\alpha})<L_{s_j}(\widehat{\beta}).
\]
The first and last orders are $\OO$ and $\OO^{\rev}$, respectively. All
changes in comparisons on $\Lambda$ from $\OO_{j-1}$ to $\OO_j$ occur at
the parameter $\theta_j$.

To identify the dihedral subgroups involved in this change, define an
equivalence relation on $\Lambda$ by
\[
 \alpha\sim_j\beta
 \quad\Longleftrightarrow\quad
 L_{\theta_j}(\widehat{\alpha})=L_{\theta_j}(\widehat{\beta}).
\]
Comparisons between different classes remain unchanged, whereas all
comparisons within a class are reversed.

Let $C$ be a class containing at least two roots. Choose distinct \(\alpha,\beta\in C\). If \(C\) contains another
element \(\gamma\), then \(\widehat{\gamma}-\widehat{\alpha}\) and
\(\widehat{\beta}-\widehat{\alpha}\) both vanish under \(L_{\theta_j}\), so
they are scalar multiples by the preceding argument. Hence
\[
U=\Span_{\R}C
=\Span_{\R}\{\widehat{\alpha},\widehat{\beta}\}
\]
is two-dimensional. By Lemma~\ref{lem:coset},
\[
 D_U=\langle t_\alpha:\alpha\in\Phi\cap U\rangle
\]
is a dihedral reflection subgroup. All its normalized positive roots lie
on the line $U\cap\{H=1\}$. Choose distinct \(\alpha,\beta\in C\). Since
\(\widehat{\alpha},\widehat{\beta}\) and all normalized positive roots of \(D_U\)
lie on the line \(U\cap\{H=1\}\), for any distinct
\(\mu,\nu\in\Phi^+(D_U)\), there exists \(\lambda\ne0\) such that
\[
\widehat{\mu}-\widehat{\nu}=\lambda(\widehat{\alpha}-\widehat{\beta}).
\]
Hence \(L_{\theta_j}(\widehat{\mu}-\widehat{\nu})=0\), so the comparison of
\(t_\mu\) and \(t_\nu\) reverses at \(\theta_j\).
The restrictions of $\OO_{j-1}$ and $\OO_j$ to $D_U\cap T$ are therefore
reverse orders.

We now define $\sigma_j$. Given a path
\[
 p:x_0\edge{r_1}x_1\edge{r_2}\cdots\edge{r_h}x_h,
\]
put
\[
 \lambda_i=L_{\theta_j}(\widehat{\alpha_{r_i}})
 \qquad(1\leq i\leq h).
\]
For \(1\leq i<h\), cut the path at \(x_i\) if and only if
\(\lambda_i\ne\lambda_{i+1}\). These cuts determine a unique decomposition
\[
 p=q_1\cdots q_N,
\]
where each \(q_\nu\) is a maximal consecutive subpath whose
edge labels have the same \(\lambda_i\)-value.

We now consider the \(q_i\) in the above decomposition that have
at least two edges. Write
\[
q_i:y_0\longrightarrow y_1\longrightarrow\cdots
\longrightarrow y_k,\qquad k\geq2.
\]
By construction, all edge labels of \(q_i\) have the same
\(L_{\theta_j}\)-value, so their corresponding positive roots
belong to a single equivalence class \(C\). Since \(q_i\) has
more than one edge and consecutive labels are distinct, \(C\)
contains at least two roots. Put \(U=\Span_{\R}C\).
Then every label of \(q_i\) belongs to \(D_U\), so all vertices
of \(q_i\) lie in the coset \(y_0D_U\).
Choose $z$ of minimum $\ell_W$-length in this coset and write
\[
 y_i=zw_i,\qquad w_i\in D_U.
\]
By Lemma~\ref{lem:coset}, the path $q$ corresponds to a directed path
\[
 w_0\longrightarrow w_1\longrightarrow\cdots\longrightarrow w_k
\]
in $D_U$ with the same labels. Applying
Proposition~\ref{prop:dihedral-bijection} in the order $\OO_j$, take the
unique directed path
\[
 w'_0\longrightarrow w'_1\longrightarrow\cdots\longrightarrow w'_k
\]
such that
\[
 w'_0=w_0,\qquad w'_k=w_k,\qquad
 \ell_{D_U}(w'_i)=\ell_{D_U}(w_i)\quad(0\leq i\leq k),
\]
and
\[
 \wt_{\OO_j}(w'_0\longrightarrow\cdots\longrightarrow w'_k)
 =\wt_{\OO_{j-1}}(w_0\longrightarrow\cdots\longrightarrow w_k).
\]
Replace $q$ by
\[
 q':zw'_0\longrightarrow zw'_1\longrightarrow\cdots\longrightarrow zw'_k.
\]
This replacement preserves the endpoints, the number of edges, and satisfy \[
\wt_{\OO_j}(q')=\wt_{\OO_{j-1}}(q).
\]

Perform these replacements on all subpaths and define
\[
 \sigma_j(p)=q'_1\cdots q'_N,
\]
where $q'_i=q_i$ for every one-edge subpath. Write $\first(p)=r_1$.
Proposition~\ref{prop:step} will prove that $\sigma_j$ is a bijection
and has the
required properties.

\begin{proposition}\label{prop:step}
For every $h\geq1$ and $1\leq j\leq m$, the map
\[
 \sigma_j:\PP_h(u,v)\longrightarrow\PP_h(u,v)
\]
is a bijection, and for every $p\in\PP_h(u,v)$,
\[
 \wt_{\OO_j}(\sigma_j(p))=\wt_{\OO_{j-1}}(p).
\]
If $\wt_{\OO_{j-1}}(p)$ begins with $a$, then
\[
 \first(p)\leq_{\OO}\first(\sigma_j(p)),
\]
where the inequality is read in the fixed initial reflection order $\OO$.
\end{proposition}

\begin{proof}
Write the decomposition of \(p\) defined above as
\[
p=q_1\cdots q_N,
\]
and let
\[
p'=q'_1\cdots q'_N
\]
be the path obtained by replacing each \(q_i\) as above.
By the preceding discussion, \(p'\in\PP_h(u,v)\).

If \(q_\nu\) has at least two edges, the labels of both
\(q_\nu\) and \(q'_\nu\) belong to \(D_U\). Hence their
normalized roots lie on \(U\cap\{H=1\}\), where
\(L_{\theta_j}\) is constant with value \(\mu_\nu\).
If \(q_\nu\) has one edge, then \(q'_\nu=q_\nu\).
Thus all labels of \(q'_\nu\) have the same \(L_{\theta_j}\)-value
\(\mu_\nu\).

Since \(\mu_\nu\ne\mu_{\nu+1}\), the cuts in \(p'\) occur at
the same vertices, so its decomposition is
\[
p'=q'_1\cdots q'_N.
\]
Now interchange \(\OO_{j-1}\) and \(\OO_j\) and apply the
same construction to \(p'\). Each \(q'_\nu\) is replaced by
the unique path with the same endpoints and the same sequence
of \(\ell_{D_U}\)-lengths, whose \(\OO_{j-1}\)-word is
\[
\wt_{\OO_j}(q'_\nu)=\wt_{\OO_{j-1}}(q_\nu).
\]
By Proposition~\ref{prop:dihedral-bijection}, this path is
\(q_\nu\). Hence the reversed construction is the inverse
of \(\sigma_j\).

By construction,
\[
\wt_{\OO_j}(q'_\nu)=\wt_{\OO_{j-1}}(q_\nu).
\]
For each \(1\leq\nu<N\), the last label of \(q_\nu\) and
the first label of \(q_{\nu+1}\) have distinct
\(L_{\theta_j}\)-values \(\mu_\nu\) and \(\mu_{\nu+1}\).
The two labels belong to
different equivalence classes, so their order is unchanged
from \(\OO_{j-1}\) to \(\OO_j\). Since these values are preserved by the
replacement, the corresponding letter is unchanged. Hence
\[
\wt_{\OO_j}(p')=\wt_{\OO_{j-1}}(p).
\]

Finally, suppose that \(\wt_{\OO_{j-1}}(p)\) begins with \(a\).
If \(q_1\) has only one edge, then
\[
\first(p')=\first(p).
\]
Otherwise, write the first two edges of \(q_1\) in the above
coset coordinates as
\[
w_0\longrightarrow w_1\longrightarrow w_2,
\qquad w_i\in D_U,
\]
and put \(k=\ell_{D_U}(w_1)\). Let \(x,y\) be the two elements
of length \(k\), labelled so that
\[
A=w_0^{-1}x,\qquad B=w_0^{-1}y,\qquad
A<_{\OO_{j-1}}B.
\]
By Lemma~\ref{lem:two-edge}, the path through \(x\) is ascending
and the path through \(y\) is descending. Hence
\[
\first(p)=A.
\]

The path \(q'_1\) has the same \(D_U\)-length sequence and
ascent--descent word as \(q_1\), read in \(\OO_j\). Since
\(\OO_j\) reverses \(\OO_{j-1}\) on \(D_U\cap T\), we have
\(B<_{\OO_j}A\). By Lemma~\ref{lem:two-edge},
\[
\first(p')=B.
\]

Since \(A\) and \(B\) label edges of \(p\) and \(p'\),
respectively, their positive roots belong to \(\Lambda\).
Their comparison reverses at step \(j\), and each pair of
positive roots in \(\Lambda\) reverses its order exactly once
along \(\OO_0,\ldots,\OO_m\). Thus
\[
A<_{\OO}B,
\]
which proves the required inequality.
\end{proof}

Let \(\tau_0\) be the identity and
\(\tau_j=\sigma_j\circ\cdots\circ\sigma_1\) for \(1\leq j\leq m\);
write \(\tau=\tau_m\). By Proposition~\ref{prop:step},
\[
\wt_{\OO^{\rev}}(\tau p)=\wt_{\OO}(p).
\]
Since
\(\wt_{\OO^{\rev}}(q)=\overline{\wt_{\OO}(q)}\) for every path \(q\),
we obtain
\begin{equation}\label{eq:tau}
 \wt_{\OO}(\tau p)=\overline{\wt_{\OO}(p)}.
\end{equation}
For an $a,b$-word $w$ of length $h-1$, define the set
\[
 \PP_{h,w}(u,v;\OO')=
 \{p\in\PP_h(u,v):\wt_{\OO'}(p)=w\}.
\]
Every $\tau_j$ restricts to a bijection from
$\PP_{h,w}(u,v;\OO)$ onto $\PP_{h,w}(u,v;\OO_j)$.
For a word beginning with $a$, the first reflection is nondecreasing in
$\OO$ throughout the sequence $p,\tau_1p,\ldots,\tau_mp$.

\section{A recurrence  for $G_{u,v}^{J,h}(c,d; \OO)$}\label{sec:initial}

In this section, we use the bijections from Section~\ref{sec:dihedral} to express
$G_{u,v}^{J,h}(c,d; \OO)$ as a sum over paths whose first reflection leaves $J$.
We then describe these paths by their first two edges and derive
a recurrence  for $2G_{u,v}^{J,h}(c,d; \OO)$ as given in  \eqref{eq:G-recurrence}.

Fix $h\geq2$, an initial segment $J$ of $\OO$, and the bijections
$\sigma_1,\ldots,\sigma_m$ from Section~\ref{sec:dihedral}. 

For $1\leq j\leq m$, define
\[
 \mathcal E_j=
 \left\{
 p\in\PP_h(u,v):
 \begin{array}{l}
 \wt_{\OO_{j-1}}(p)\text{ begins with }a,\\
 \first(p)\in J,\quad \first(\sigma_jp)\notin J
 \end{array}
 \right\}.
\]
For $p\in\mathcal E_j$, write
$\wt_{\OO_{j-1}}(p)=aw_p$, and define
\[
 E_j=\sum_{p\in\mathcal E_j}w_p.
\]

The following lemma expresses $G_{u,v}^{J,h}(c,d; \OO)$ as the sum of the polynomials
$E_j$.
\begin{lemma}
The polynomial $G_{u,v}^{J,h}(c,d; \OO)$ in~\eqref{KD-09} satisfies
\begin{equation}\label{eq:G-sum}
 G_{u,v}^{J,h}(c,d; \OO)=\sum_{j=1}^m E_j.
\end{equation}
\end{lemma}

\begin{proof}
For a word $w$ of degree $h-2$, the decomposition $Q^{J,h}_{u,v}=F_{u,v}^{J,h}(c,d; \OO)+aG_{u,v}^{J,h}(c,d; \OO)$
and invariance of $F_{u,v}^{J,h}(c,d; \OO)$ under the involution give
\begin{equation}\label{eq:G-coefficient}
 [w]G_{u,v}^{J,h}(c,d; \OO)=[aw]Q^{J,h}_{u,v}-[b\overline w]Q^{J,h}_{u,v}.
\end{equation}
Indeed, $aG_{u,v}^{J,h}(c,d; \OO)$ contributes $[w]G_{u,v}^{J,h}(c,d; \OO)$ to the first coefficient and nothing
to the second, while the two $F_{u,v}^{J,h}(c,d; \OO)$ coefficients agree.

By~\eqref{eq:tau}, $\tau$ pairs the entire set
$\PP_{h,aw}(u,v;\OO)$ with $\PP_{h,b\overline w}(u,v;\OO)$.
Let $\ind_{\{C\}}$ denote $1$ if a condition $C$ holds and $0$ otherwise.
The right side of~\eqref{eq:G-coefficient} is therefore
\begin{equation*}
 \sum_{\substack{p\in\PP_h(u,v)\\\wt_{\OO}(p)=aw}}
 \left(\ind_{\{\first(p)\in J\}}-
       \ind_{\{\first(\tau p)\in J\}}\right).
\end{equation*}
Each summand telescopes as
\[
 \ind_{\{\first(p)\in J\}}-\ind_{\{\first(\tau p)\in J\}}
 =\sum_{j=1}^m
 \left(\ind_{\{\first(\tau_{j-1}p)\in J\}}-
       \ind_{\{\first(\tau_jp)\in J\}}\right).
\]
The word of every \(\tau_jp\) read in \(\OO_j\) is \(aw\).
Proposition~\ref{prop:step} makes its first label nondecreasing in the initial
order. Since \(J\) is an initial segment there, every difference is \(0\) or \(1\),
and \(1\) occurs exactly when the first reflection leaves \(J\). Along this sequence,
the first reflection can leave \(J\) at most once and cannot enter it.

For each \(j\), we have
\[
\sum_{\substack{p\in\PP_h(u,v)\\
                 \wt_{\OO}(p)=aw}}
\left(
\ind_{\{\first(\tau_{j-1}p)\in J\}}
-\ind_{\{\first(\tau_jp)\in J\}}
\right)
=[w]E_j.
\]
This proves~\eqref{eq:G-sum}
coefficient by coefficient.
\end{proof}

We now describe $\mathcal E_j$ using the first two edges of a path.
For a directed two-edge path
\[
 \pi=(u\edge r x\edge s y)
\]
in \([u,v]\) satisfying
\[
 L_{\theta_j}(\widehat{\alpha}_r)
 =L_{\theta_j}(\widehat{\alpha}_s),
\]
we define the corresponding vertex \(x^*\) as follows.
 Put
\[
 U=\Span_{\R}\{\alpha_r,\alpha_s\},
 \qquad
 D_U=\langle t_\alpha:\alpha\in\Phi\cap U\rangle.
\]
By Lemma~\ref{lem:coset}, $D_U$ is a dihedral reflection subgroup.
Since $x=ur$ and $y=urs$, the vertices $u,x,y$ belong to the coset $uD_U$.

Choose an element $z$ of minimum $\ell_W$-length in this coset, and put
\[
 k=\ell_{D_U}(z^{-1}x).
\]
Write \(u=zw_0\), \(x=zw_1\), and \(y=zw_2\), where
\(w_0,w_1,w_2\in D_U\). By Lemma~\ref{lem:coset},
\[
w_0\longrightarrow w_1\longrightarrow w_2
\]
is a directed path in \(D_U\). Hence
\[
 \ell_{D_U}(z^{-1}u)<k<\ell_{D_U}(z^{-1}y),
\]
and both consecutive length differences are odd.
There are exactly two elements of $D_U$ of length $k$.
Let $w^*\ne z^{-1}x$ be the other one, and define
\[
 x^*=zw^*,\qquad r^*=u^{-1}x^*.
\]
Replacing $z^{-1}x$ by $w^*$ preserves the two positive odd length
differences. 
By Proposition~\ref{prop:dihedral-bijection}, we have
\[
z^{-1}u\longrightarrow w^*\longrightarrow z^{-1}y
\]
in \(D_U\). Lemma~\ref{lem:coset}  shows that
\[
 u\edge{r^*}x^*\longrightarrow y
\]
is a directed Bruhat path. 

Let $\Pi_j$ be the set of the above two-edge paths satisfying
\begin{equation}\label{eq:prefix-condition}
 r<_{\OO_{j-1}}s,\qquad r\in J,\qquad r^*\notin J.
\end{equation}
Here $x^*$ and $r^*$ are obtained from $\pi$ as above, and $J$ is the
fixed initial segment of $\OO$.

\begin{lemma}\label{lem:tails}
For $h\geq3$, the set $\mathcal E_j$ is the disjoint union
\begin{equation*}
 \mathcal E_j=\bigsqcup_{\pi=(u\to x\to y)\in\Pi_j}
 \{\pi\cdot q:q\in\PP_{h-2}(y,v)\}.
\end{equation*}
\end{lemma}

\begin{proof}
Let $p\in\PP_h(u,v)$, and write
\[
 p=(u\edge r x\edge s y\longrightarrow\cdots\longrightarrow v).
\]
First suppose that
\[
 L_{\theta_j}(\widehat{\alpha_r})=L_{\theta_j}(\widehat{\alpha_s}),
 \qquad r<_{\OO_{j-1}}s.
\]
We claim that \(\sigma_j(p)\) begins with
\[
u\edge{r^*}x^*,
\]
so that \(\first(\sigma_j(p))=r^*\).

Since the first two labels of \(p\) have the same
\(L_{\theta_j}\)-value, they belong to the same subpath \(q_1\).
All labels of \(q_1\) therefore belong to the same
\(\sim_j\)-class. Their roots lie in
\[
U=\Span_{\R}\{\alpha_r,\alpha_s\}.
\]
Thus all labels of \(q_1\) belong to \(D_U\), and all its vertices
lie in \(uD_U=zD_U\).

Write
\[
u=zw_0,\qquad x=zw_1,\qquad y=zw_2,
\]
and put \(k=\ell_{D_U}(w_1)\). The two vertices of \(zD_U\)
of \(D_U\)-length \(k\) are \(x\) and \(x^*\). By the
construction of \(x^*\), both
\[
u\longrightarrow x\longrightarrow y,
\qquad
u\longrightarrow x^*\longrightarrow y
\]
are directed Bruhat paths. Since \(r<_{\OO_{j-1}}s\), the first
path is ascending. It follows from Lemma~\ref{lem:two-edge} that
\[
r<_{\OO_{j-1}}r^*.
\]
Since \(\OO_j\) reverses \(\OO_{j-1}\) on \(D_U\cap T\), we obtain
\[
r^*<_{\OO_j}r.
\]

Write the first two edges of \(q'_1\) as
\[
u\longrightarrow x'\longrightarrow y'.
\]
By construction,
\[
\ell_{D_U}(z^{-1}x')=k,\qquad
\ell_{D_U}(z^{-1}y')=\ell_{D_U}(z^{-1}y).
\]
Since \(x\) and \(x^*\) are the two vertices of \(D_U\)-length
\(k\) in \(zD_U\), we have \(x'\in\{x,x^*\}\).
Both
\[
u\longrightarrow x\longrightarrow y',
\qquad
u\longrightarrow x^*\longrightarrow y'
\]
are directed Bruhat paths, since their consecutive \(D_U\)-length
differences are positive and odd. By Lemma~\ref{lem:two-edge}
and \(r^*<_{\OO_j}r\), the path through \(x^*\) is ascending
and the path through \(x\) is descending in \(\OO_j\).
Since \(q'_1\) begins with an ascent, we obtain
\[
x'=x^*,\qquad \first(\sigma_j(p))=r^*.
\]

Now let \(p\in\mathcal E_j\). Since
\(\first(p)\in J\) and \(\first(\sigma_jp)\notin J\),
the first subpath \(q_1\) has at least two edges, as one-edge
subpaths are unchanged. Thus 
\[
L_{\theta_j}(\widehat{\alpha_r})
=L_{\theta_j}(\widehat{\alpha_s}).
\]
Moreover, \(\wt_{\OO_{j-1}}(p)\) begins with \(a\), so
\(r<_{\OO_{j-1}}s\). By the claim,
\(\first(\sigma_jp)=r^*\). Hence \(r\in J\) and \(r^*\notin J\),
so \(\pi=(u\edge r x\edge s y)\in\Pi_j\). The remaining
\(h-2\) edges form a path in \(\PP_{h-2}(y,v)\).

Conversely, let \(\pi=(u\edge r x\edge s y)\in\Pi_j\) and
\(q\in\PP_{h-2}(y,v)\). For \(p=\pi\cdot q\), the first two
labels have the same \(L_{\theta_j}\)-value, so they belong
to the same subpath \(q_1\). Since \(r<_{\OO_{j-1}}s\), the
word of \(p\) begins with \(a\). Again by the claim,
\[
\first(\sigma_jp)=r^*.
\]
By~\eqref{eq:prefix-condition}, \(r\in J\) and \(r^*\notin J\).
Hence \(p\in\mathcal E_j\).
\end{proof}

Let \(h\geq3\), fix \(j\in\{1,\ldots,m\}\), and let
\[
\pi=(u\edge r x\edge s y)\in\Pi_j.
\]
Put
\[
Q=Q^{<s,h-2}_{y,v}(a,b;\OO_{j-1}).
\]
By~\eqref{eq:Karu}, write
\[
Q=F_{j,\pi}+aG_{j,\pi},
\qquad F_{j,\pi},G_{j,\pi}\in\cdalg.
\]

By Lemma~\ref{lem:tails}, the paths in \(\mathcal E_j\) with
initial segment \(\pi\) are precisely
\[
\{\pi\cdot q:q\in\PP_{h-2}(y,v)\}.
\]
Since \(r<_{\OO_{j-1}}s\), the word
\(\wt_{\OO_{j-1}}(\pi\cdot q)\) of each such path begins with \(a\). Let \(N_{j,\pi}\) be the sum of the words obtained by
deleting this initial \(a\). Then
\[
N_{j,\pi}=N_s(x,v;h-1,\OO_{j-1}),
\qquad
E_j=\sum_{\pi\in\Pi_j}N_{j,\pi}.
\]

For a polynomial $P\in\abalg$, its symmetrization   means
$P+\overline P$. We apply this operation to $N_r$.
In the reverse order, the tails whose first reflection is below $r$ are exactly
those whose first reflection is above $r$ in the original order.
The generating polynomial over these tails,   
computed in the reverse order, is
\begin{equation*}
 \overline{\Phi-Q}=\Phi-F-bG=(\Phi-F-cG)+aG.
\end{equation*}
By uniqueness of the decomposition~\eqref{eq:Karu}, the two $cd$-polynomials in its decomposition are
$F^\vee=\Psi-F-cG$ and $G$. Then~\eqref{eq:N} becomes
\[
 N_r=bF+aF^\vee+dG,
\]
and therefore
\begin{equation}\label{eq:symmetry}
 N_r+\overline{N_r}=c(F+F^\vee)+2dG.
\end{equation}

By \eqref{eq:symmetry}, we see  that 
\[
N_{j,\pi}+\overline{N_{j,\pi}}
=c(F_{j,\pi}+F_{j,\pi}^{\vee})+2dG_{j,\pi}.
\]
Since \(G_{u,v}^{J,h}(c,d; \OO)\in\cdalg\), we have
\(\overline{G_{u,v}^{J,h}(c,d; \OO)}=G_{u,v}^{J,h}(c,d; \OO)\). 
It follows from~\eqref{eq:G-sum} that
\begin{equation}\label{eq:G-recurrence}
\begin{aligned}
2G_{u,v}^{J,h}(c,d; \OO)
&=\sum_{j=1}^m(E_j+\overline{E_j})\\
&=\sum_{j=1}^m\sum_{\pi\in\Pi_j}
  (N_{j,\pi}+\overline{N_{j,\pi}})\\
&=\sum_{j=1}^m\sum_{\pi\in\Pi_j}
  \bigl(c(F_{j,\pi}+F_{j,\pi}^{\vee})
  +2dG_{j,\pi}\bigr).
\end{aligned}
\end{equation}

\section{Proof of Theorem \ref{thm:restricted}}\label{sec:nonnegativity}

The proof of Theorem \ref{thm:restricted} is by induction
on $h$, relying on   the recurrence for $F_{u,v}^{J,h}(c,d; \OO)$ in \eqref{eq:F-recurrence}  as well as the recurrence  for $G_{u,v}^{J,h}(c,d; \OO)$ in  \eqref{eq:G-recurrence}. 

For the initial condition  $h=1$, there is   one edge from $u$ to $v$. By definition, it is easily seen that 
$Q^{J,1}_{u,v}\in\{0,1\}$, and so $F_{u,v}^{J,1}(c,d; \OO)=Q^{J,1}_{u,v}$ and $G_{u,v}^{J,1}(c,d; \OO)=0$.
For $h=2$, the recurrence in \eqref{eq:F-recurrence}, togethter with the case $h=1$, gives
$F_{u,v}^{J,2}(c,d; \OO)\in\cdpos$. By the formula in  \eqref{eq:G-sum}, we obtain that 
\[
 G_{u,v}^{J,2}(c,d; \OO)=\sum_{j=1}^m E_j.
\]
Each summand defining $E_j$ is then the empty word $1$.
Thus $G_{u,v}^{J,2}(c,d; \OO)\in\cdpos$.

We now consider the case $h\geq3$. By~\eqref{eq:F-recurrence}, $F_{u,v}^{J,h}(c,d; \OO)$ is a sum of terms
$cF_{x,v}^{<r,h-1}(c,d; \OO)+dG_{x,v}^{<r,h-1}(c,d; \OO)$. Applying  the induction hypothesis,
\[
 F_{u,v}^{J,h}(c,d; \OO)\in\cdpos.
\]
On the other hand, 
 \eqref{eq:G-recurrence} tells that 
\[
2G_{u,v}^{J,h}(c,d; \OO)
=\sum_{j=1}^m\sum_{\pi\in\Pi_j}
\bigl(c(F_{j,\pi}+F_{j,\pi}^{\vee})+2dG_{j,\pi}\bigr),
\]
where \(F_{j,\pi}=F_{y,v}^{<s,h-2}(c,d; \OO_{j-1})\),
\(G_{j,\pi}=G_{y,v}^{<s,h-2}(c,d; \OO_{j-1})\), and
\(F_{j,\pi}^{\vee}=F_{y,v}^{<s,h-2}(c,d; \OO_{j-1}^{\rev})\).
Again, using the induction hypothesis,
\[
F_{j,\pi},\quad F_{j,\pi}^{\vee},\quad
G_{j,\pi}\in\cdpos.
\]
This implies that  \(2G_{u,v}^{J,h}(c,d; \OO)\in\cdpos\), and so  \(G_{u,v}^{J,h}(c,d; \OO)\in\cdpos\), completing the  proof of Theorem \ref{thm:restricted}.

\end{document}